\documentclass[preprint,12pt,a4paper,nonatbib,nopreprintline]{elsarticle}
\usepackage[T1]{fontenc}
\usepackage[utf8]{inputenc}
\usepackage{lmodern}
\usepackage[margin=1in]{geometry}
\usepackage{microtype}
\usepackage{amsmath,amssymb}
\usepackage{booktabs,array,ragged2e}
\usepackage{caption}
\usepackage[american]{babel}
\usepackage{csquotes}
\usepackage[hyphens]{url}
\makeatletter
\let\c@author\relax

\makeatother
\usepackage[backend=biber,style=apa,natbib=true]{biblatex}
\usepackage{xcolor}
\usepackage[colorlinks=true,urlcolor=blue,linkcolor=black,citecolor=black]{hyperref}
\hypersetup{pdflang={en-US}}
\usepackage{placeins}
\usepackage{setspace}
\allowdisplaybreaks
\begin{document}
\begin{frontmatter}
\title{Optimal Program Design in Elite Figure Skating\\[0.5em]
  {\large October 29, 2026}}
\author{Gleb Vasiliev\fnref{orcid}}
\fntext[orcid]{ORCID: \url{https://orcid.org/0000-0003-3529-8102}.}
\ead{gleb@torosresearch.com}
\affiliation{
  organization={HSE University, Laboratory of Sports Studies},
  addressline={11 Pokrovsky Boulevard},
  city={Moscow},
  country={Russian Federation}
}
\begin{abstract}
Choosing the technical content of a figure skating program requires making decisions about both elements and their order. I propose a framework that combines predictions from historical competition protocols with mixed-integer linear programming. For each skater and event, candidate elements are drawn from the preceding two years, and the main model selects a complete program satisfying the encoded International Skating Union composition rules. The analysis covers 13,876 complete programs from 2018 to 2024. In a holdout of 2,500 programs allowing changes in content and order, optimized layouts score 8.25 points higher on average when both layouts are evaluated with the main model. Positive estimated differences remain under a difficulty limit based on the skater's highest recent total base value, and element selection is stable under the tested changes in predicted scores. A dynamic extension allows for carryover after severe execution errors and accumulated load under supplied element load profiles. Calibration supports a small association between earlier errors and later execution, while the additional load penalty is zero in all eight examined profiles. This framework provides program alternatives for assessment by coaches and choreographers.
\end{abstract}
\begin{keyword}
OR in sports \sep figure skating \sep program design \sep mixed-integer linear programming \sep performance prediction \sep decision support
\renewcommand{\JEL}{\par\noindent\textit{JEL Classification:\space}}
\JEL C61, Z20
\end{keyword}
\end{frontmatter}

\hypersetup{
  pdftitle={Optimal Program Design in Elite Figure Skating},
  pdfauthor={Gleb Vasiliev},
  pdfsubject={Figure skating program optimization},
  pdfkeywords={OR in sports, figure skating, program design, mixed-integer linear programming, performance prediction, decision support}
}
\clearpage
\section{Introduction}

Competitive performance depends on the actions selected, their order, and their execution. This matters when a plan must be chosen in advance, its parts compete for limited capacity, and the most difficult plan may not be the one that performs best. In judged sports with formal content rules, athletes and coaches choose a set of actions before the competition and arrange them to obtain the highest value while accounting for execution uncertainty.

Major competitions illustrate both sides of this decision. In elite figure skating, the competition consists of two segments: the short program and the free skate. At the 2021 World Championships, Alexandra Trusova entered the free skate in twelfth place, attempted five quadruple jumps, fell twice, but nevertheless won the free skate with 152.38 points and moved to third overall \citep{slaterAnnaShcherbakovaTakes2021, KarenChenFinishes}. Ilia Malinin provides an equally useful contrast across competitions. Six landed quadruple jumps contributed to his record free skate and a world title in 2024 \citep{grahamUSProdigyIlia2024}, whereas at the 2026 Winter Olympics, another exceptionally difficult program broke down after its opening elements. Malinin placed fifteenth in the free skate and dropped from first after the short program to eighth overall \citep{grahamAnatomyUpsetHow2026}.

These episodes can be studied systematically because the International Skating Union (ISU) assigns values to technical elements and defines how they can be assembled into a complete technical layout. Compared with the short program, the free skate gives athletes and coaches greater freedom in selecting and arranging technical content. Each recognized element has a published base value, while its realized technical value also depends on execution, technical calls, repetition and combination rules, and, for eligible jumps, second-half placement \citep{internationalskatingunionSpecialRegulationsTechnical2024}. At the same time, a well-balanced singles free skate program contains a defined mix of jumps, spins, a step sequence, and a choreographic sequence. Program difficulty, reliability, and element order must therefore be considered together when choosing a program for a particular skater.

This paper asks which complete technical layout is best for a stated objective, given the content a skater has previously demonstrated, the scoring information contained in historical protocols, and an explicit set of composition rules. To answer this question, I combine element-level prediction with mixed-integer linear programming to identify the highest-scoring feasible layout.

For each athlete and event, the candidate set contains previously demonstrated elements, including combinations and sequences previously performed as complete elements. The main optimization model selects and places these elements subject to ISU composition constraints and maximizes expected technical score, while the dynamic model uses the same feasible set but allows the route into an element to matter through carryover after earlier severe execution errors and, when external parameters are supplied, accumulated physical load.

In the holdout sample, the main model identifies an average gap of 8.25 expected technical points between the optimized and observed layouts across 2,500 programs, as well as 4.73 points in the smaller comparison with 115 programs submitted before the segment. Positive gains also remain when layouts are selected using nominal base values alone and when the optimized program cannot exceed the skater's highest recent program difficulty. The dynamic model produces relatively minor changes to the selected technical content.

The next section positions the paper within routine construction, data-driven operations research, judged performance, and execution under load and pressure. I then describe the scoring system, data, prediction, and optimization models before turning to the results and their practical limits.

\section{Related Literature}

Operations research has a long history in sport, including scheduling, tactics, forecasting, selection, and resource allocation \citep{wright50YearsSport2009}. Routine construction is closest to the present problem. \citet{koppelSkiingEasyGymnastics2022} model skill selection and sequencing across seventeen Olympic events, including figure skating, and show that computational complexity depends on scoring rules and composition constraints. It turns out that optimal routine construction in figure skating is solvable in polynomial time under their assumptions.

Following the same line of thought, I propose a routine construction framework where candidate elements come from athletes' historical performances, a predictive model assigns expected values to those elements, and a mixed-integer linear program selects a complete routine. This design belongs to a broader operations research tradition in which predictions enter an explicit decision problem \citep{misicDataAnalyticsOperations2020}. Sports applications provide direct precedents. Previous works combine athletes' performance estimates with mixed-integer linear programming to construct fantasy sports teams \citep{bealOptimisingDailyFantasy2020, beckerAnalyticalApproachFantasy2016a, bonomoMathematicalProgrammingTool2014b, papageorgiouInnovativeMethodAccurate2025a, stolyarovPredictSucceed2017}. \citet{baileyMeetOptMultieventCoaching2018} use mixed-integer programming to assign athletes to track and field events under participation constraints and alternative opponent scenarios. The closest strategic analogue comes from cycling. \citet{boilletIndividualizedOptimalStrategy2024} combine athlete-specific physiological and mechanical models to optimize rider order and power in team pursuit cycling, and \citet{cooperProject4052026} document the use of athlete information, forecasting, and mixed-integer optimization in USA Cycling's Olympic preparation. Across these studies, estimates of feasible actions become inputs to a complete constrained decision.

Figure-skating scoring rules provide a well-defined set of constraints for the optimization. Under the ISU system, the Technical Element Score (TES) sums the scores of the identified technical elements. Each element score, in turn, combines the base value credited after technical panel decisions with the panel Grade of Execution (GOE), whereas the Program Component Score (PCS) evaluates the performance more broadly \citep{internationalskatingunionSpecialRegulationsTechnical2024}. In this paper, I mainly focus on TES as it is directly connected to the technical layout decision. While a redesigned program has no observed component score and would require a separate model, empirical figure skating work shows that TES and PCS are related: \citet{chengTechnicalProgramComponent2022} report a strong association between the two score components. Nevertheless, judging remains relevant even within TES. Previous works document effects associated with national affiliation, reputation, group membership, and starting order \citep{debruinLastDanceMe2005, findlayReputationBiasFigure2004a, litmanJudgingThinIce2018, zitzewitzNationalismWinterSports2006, zitzewitzDoesTransparencyReduce2014}. Since the prediction target comprises points awarded in competition, these regularities may also enter the estimated element values.

Research on technical execution in figure skating examines why the points awarded for an element deviate from its published base value. \citet{hirosawaDeterminantAnalysisDeveloping2022a} link kinematic characteristics of the double Axel to GOE. Extending the analysis across two World Championships, \citet{hirosawaCanMachineLearning2026} finds that simple kinematic measurements retain explanatory value, although some previously proposed indicators do not. Biomechanical studies also show how technical demands change with jump difficulty. Comparing triple and quadruple toe loops, \citet{kingFigureSkatingCharacteristics2004} find that quadruples involve faster rotation and a tighter body position maintained for longer than triples. \citet{kingPerformingTripleQuadruple2005} further explains how bringing the arms and legs closer to the rotation axis increases rotational velocity. Recent evidence among youth skaters associates more difficult Axel-type jumps with changes in propulsion mechanics and greater lower-limb muscle activation \citep{kogaLowerLimbBiomechanical2025}. Repeated-jump testing among national team pairs documents declining power and changes in technique \citep{sandsComparisonPairsFigure2012}. At the program level, elite skaters performed simulated competitive programs at approximately 89\% of maximal oxygen uptake and reached substantial blood lactate concentrations \citep{kjaerPhysiologicalProfileIncidence1992}. These findings support an ordinal distinction between less and more demanding elements and motivate representing load as an accumulated state. A common numerical load scale and universal recovery rate remain unidentified; the optimization therefore may treat its load parameters as conditional inputs and examine their sensitivity to alternative profiles.

Competition evidence also suggests that salient reference points can affect skaters' effort choices \citep{chikishMultipleReferencePoints2026}. In addition, it appears that elite skaters and choreographers reconcile technical requirements with the artistic construction of the program \citep{jiGlidingEdgeIron2022}.

While the order of elements matters at least because late jumps receive a second-half bonus, earlier content may also affect the physical or psychological state in which later elements are attempted. Evidence from individual sports including alpine skiing, archery, biathlon, darts, and tennis shows that performance under pressure varies with context and task \citep{bucciolChokingPressureArchery2020b, buhrenExpectationsGenderChoking2024, cohen-zadaChokingPressureGender2017a, harb-wuChokingPressureFront2019b, liGenderDifferencesSkilled2024, ottingPerformancePressureSkill2020a}. \citet{minEffectsMixedGenderCompetition2022} analyzes 127 international figure skating competitions and connects pressure situations with execution mistakes, although the focus of the study is the gender differences in competitive pressure environments. While Min's analysis does not consider persistence of mistakes within a program, all these findings provide a reason to explore whether a serious error is followed by weaker execution of later elements, with choking being one potential explanation for the estimated pattern.

Taken together, existing studies have examined the complexity of routine construction, judged scores, technical execution, physiological demand, and performance under pressure. This paper combines predicted element values with a rule-constrained optimization model and examines whether carryover from earlier severe errors and supplied load profiles change the recommended program.

\section{Scoring System}

Senior singles free skating is governed by a detailed scoring system. This section focuses on the scores and composition rules that shape the technical layout selected before the competition \citep{internationalskatingunionSpecialRegulationsTechnical2024}. The description below refers to the rules used during the period represented in the 2018 to 2024 sample. During this period, a complete senior free skate offered twelve technical positions under the seven-jump structure. Later rule changes fall outside the analysis.

The total segment score combines the Technical Element Score (TES) and Program Component Score (PCS), after deductions for falls, time violations, and other infractions. TES is the sum of the credited scores of the technical elements, whereas PCS evaluates the program as a whole. This paper concentrates on TES. An unperformed redesigned layout has no observed PCS, thus optimized and observed layouts are compared in TES points.

Each technical element has a base value (BV) listed in the applicable Scale of Values (SOV) \citep{isuSOV2018,isuSOV2019,isuSOV2022}. For jumps, BV depends on the jump type and number of rotations; for spins and step sequences, it also depends on the level assigned by the technical panel. Each judge awards a GOE on a scale from -5 to +5, and the SOV converts each grade into an element-specific numerical value. With five or more judges, the highest and lowest numerical values are discarded; with fewer than five, all values are retained. The remaining values are averaged and rounded to two decimal places. This trimmed mean is the panel GOE reported in the protocol, which is added to the protocol BV to obtain the element score. A jump combination or sequence is scored as one element: the base values of its component jumps are combined, while its numerical GOE values are determined by the most difficult jump \citep{internationalskatingunionSpecialRegulationsTechnical2024}.

The technical panel identifies the performed element and its level where applicable. It also records decisions concerning rotation, take-off edge, repetitions, sequences, and validity. An under-rotated or downgraded jump, an edge call, a repetition, or an invalid element can change the identity of an element or protocol BV. Some errors must also be reflected in the GOEs awarded by the judges. These calls remain distinct from the judges' evaluation of execution, although both contribute to the final element score.

Under the rules represented in the sample, a well-balanced senior singles free skate program contained a maximum of seven jump elements, including at least one Axel-type jump, as well as a maximum of three spins, one step sequence, and one choreographic sequence \citep{internationalskatingunionSpecialRegulationsTechnical2024}. The three spins had to include a spin combination, a flying spin or a spin with a flying entrance, and a spin with only one position. One spin could satisfy more than one of these requirements, but all selected spins had to have different characters, as identified by their abbreviations. Although, strictly speaking, these regulations provide upper and lower bounds, athletes typically fill all twelve technical positions to maximize their scores. Therefore, the corresponding constraints should enter the model as equalities.

A jump element may be a solo jump, a jump combination, or a jump sequence. A free skate could contain up to three jump combinations, or two jump combinations and one jump sequence. Further, one combination or sequence could contain as many as three jumps, while the other two could contain no more than two jumps each. The definition and valuation of a jump sequence changed during the sample period. Through 2021/22, a sequence contained exactly two jumps, the second of which was Axel-type, and received 80\% of the jumps' combined value. From 2022/23 onward, a sequence could contain two or three jumps, with the second and/or third jump Axel-type, and received full BV. The analysis applies the rule used in the season of each event.

Jump repetitions were also restricted. Any double jump, including the double Axel, could appear no more than twice in the program. Among triple and quadruple jumps, only two jump types could be performed twice, and only one of those repeated types could be a quadruple. No triple or quadruple jump could be attempted more than twice. A repeated triple or quadruple received full value when at least one occurrence formed part of a combination or sequence. If both occurrences were solo jumps, the second received 70\% of its listed value. Therefore, repeating a jump changed both the remaining repetition capacity and the available combination structures.

As for the non-jump elements, the scoring is more straightforward: the technical panel assigned levels to spins and the step sequence, with higher levels receiving higher BV, while the choreographic sequence was not leveled and had a fixed BV. Further, judges awarded GOE for each of these five elements.

Eligible jumps beginning in the second half of the program received a factor of 1.1 on base value; the panel GOE was not multiplied. The second half began at the midpoint of the required program time, and the factor applied only to the final three jump elements that began in that half. Each factored BV was rounded to two decimal places \citep{internationalskatingunionSpecialRegulationsTechnical2024}.

The scoring consequence of one choice can therefore depend on choices made elsewhere in the program. The next section expresses these relationships as optimization constraints.

\section{Methods}

\subsection{Data}

The data come from SkatingScores (\url{https://skatingscores.com/}), a well-known figure skating statistics website containing parsed protocols from major senior national and international events. Each row in the raw data records the athlete and event, date, executed element and order, base value, GOE information, element score, special marks, reported segment score, and available deductions. Additionally, I use the official ISU website (\url{https://www.isu.org/}) to encode rules, extract season-specific base values for the elements, and also download available official planned program content files.

I restrict the sample to senior singles free skates held from 1 August 2018 to 8 June 2024. This produces 166,512 element observations from 13,876 athlete-event programs performed by 2,342 skaters. Using 19 August 2023 as the holdout boundary assigns 11,125 programs to the pre-holdout period and 2,751 to the holdout. Prior demonstrated content supports joint recomposition and reordering for 2,500 holdout programs, which form the primary comparison. Another 241 holdout programs yield solutions with fixed composition, whereas 10 observed programs are ineligible according to the ISU rules. Planned content produces 115 complete comparisons.

\subsection{Data Preprocessing}

For each element from the raw protocol, I create a normalized element code by removing scoring marks that do not define the element. Further, I construct indicators for jumps, Axel jumps, jump combinations, jump sequences, three-jump combinations, spins, step sequences, choreographic sequences, spin characters, repeat marks, and sequence marks.

Recorded base values may already include the second-half factor of 1.1 or the reductions applied to repeated solo jumps. I use season-specific SOV tables to remove these factors before prediction and reapply them exactly once during optimization; the effects of technical calls are retained. Protocols mark jumps receiving the bonus but do not report the elapsed times of each element. I therefore use the first marked jump as the positional boundary; when no jump is marked, I set the boundary at position seven. Finally, planned content sheets omit levels for spins and step sequences as these are assigned by the technical panel during the performance. I infer missing levels from the athlete's highest level observed before the event. When no earlier athlete observation is available, I use the value determined for the same season and element family.

\subsection{Predictive execution models}

The optimizer combines the nominal base value (BV) with a prediction of execution and technical call effects. The combined adjustment used as the prediction target is therefore calculated as the element score minus its recorded BV, plus the difference between its credited BV (with bonus and repeated-solo factors removed) and its season-specific nominal BV. Protocol GOE corresponds to the first term, whereas the second term captures changes in value related to technical calls. Therefore, the adjustment equals GOE when the credited and nominal values coincide.

For eligible element \(i\) at position \(j\), the model predicts the adjustment (\(\widehat a_{ij}\)) from the information available strictly before the event: namely, athlete history, event context, element type, observed jump structure and rotation counts, program position, start order, and previous execution history.

Bonus and repetition rules require a separate estimate of the BV affected by technical calls. An auxiliary regression uses the same predictors to estimate credited BV minus nominal BV, with the recorded bonus and repetition factors removed. Adding its prediction to nominal BV of an element \(i\) (\(BV_{i}\)) gives predicted credited BV, denoted by \(\widehat{BV}_{ij}\) and bounded between zero and \(BV_{i}\). Bonus and repetition factors act only on \(\widehat{BV}_{ij}\). In addition, I apply the official rounding operations to the predicted credited BV.

Next, a binary classifier predicts a severe execution error, defined as an element with an untrimmed mean individual GOE of -2 or lower. The classifier uses the same set of predictors, and the resulting probabilities are recalibrated by a logistic regression fitted to the expanding window predictions and corresponding outcomes in the training sample.

To account for a potential nonlinear association between the target variable and predictors, I implement all three predictive components using XGBoost \citep{chenXGBoostScalableTree2016}. Each model has 200 trees, six predictors at each split, a minimum node size of 10, a maximum depth of 5, and a learning rate of 0.05. Estimation follows a chronological validation design with an expanding window. First, I divide the training sample into six blocks by event date. The first block seeds the initial fit, and each of the following five blocks is predicted using only earlier events. The procedure is repeated for the two regressions and the classifier. Finally, I refit each model once to the complete training sample and apply it to the holdout.

\subsection{Candidate generation}

For each athlete and event \(e\), I define a set of candidate elements \(\mathcal A_e\) in the following way. When prior history exists, this set contains elements demonstrated by the skater during the preceding 730 days according to the protocols (either cleanly executed or technically called; Table~\ref{tab:a1} in Appendix reports sensitivity to this window). Jump combinations and sequences must have appeared as complete elements to be included in the set. Each candidate element is then paired with every potential program position. The optimizer chooses among these element-position options.

If there is no prior history because the event is the skater's first appearance in the data or the previously observed elements do not form a legal free skate program, the twelve elements from the current event define the composition, and only their order is optimized.

\subsection{Main model}

The main model maximizes expected technical score \eqref{eq:1} subject to the constraints \eqref{eq:2}-\eqref{eq:17}. The objective is

\begin{equation}
\label{eq:1}
\begin{aligned}
\max\quad & \sum_{i\in\mathcal A_e}\sum_{j\in\mathcal P}(BV_i+\widehat a_{ij})x_{ij}
  +\sum_{i\in\mathcal A_e}\sum_{j\in\mathcal P}d_{ij}w_{ij} \\
& {}-\sum_{i\in\mathcal A_e^{solo,3+}}\sum_{j\in\mathcal P}r_{ij}z_{ij}
  +\sum_{i\in\mathcal A_e^{solo,3+}}\sum_{j\in\mathcal P}c_{ij}u_{ij},
\end{aligned}
\end{equation}
where \(\mathcal{P} = \{ 1, \ldots , 12 \}\) is the set of all element positions, \(\mathcal A_e^{solo,3+}\subseteq\mathcal A_e\) is the subset of available elements that are solo triple or quadruple jumps, \(x_{ij}\) is the binary decision variable that equals 1 if element \(i\) is assigned to position \(j\) in the program, and 0 otherwise. The binary variables \(w_{ij}\), \(z_{ij}\), and \(u_{ij}\) activate the jump bonus, repeated solo reduction, and their joint effect, respectively. Their defining constraints appear below. Their corresponding coefficients are defined as follows: the rounded bonus increment \(d_{ij} = \operatorname{round} (1.1 \widehat{BV}_{ij}, 2) - \widehat{BV}_{ij}\) and repeated solo jump reduction \(r_{ij}=\widehat{BV}_{ij}-\operatorname{round}(0.7\widehat{BV}_{ij},2)\), where \(\operatorname{round}(v,2)\) denotes rounding to two decimal places. The interaction term \[
\begin{aligned}
c_{ij}={}&\operatorname{round}\{1.1\operatorname{round}(0.7\widehat{BV}_{ij},2),2\} 
&{}-\operatorname{round}(0.7\widehat{BV}_{ij},2)-d_{ij}
\end{aligned}
\] makes the predicted credited BV of a late repeated solo jump reflect both factors and their rounding.

I denote the complete main-model objective above by \(MainScore(x,w,z,u)\).

\subsubsection{Position constraints}

For each position, exactly one element is selected: \begin{equation}
\label{eq:2}
\sum_{i\in\mathcal A_e}x_{ij}=1,
\qquad j\in\mathcal P.
\end{equation}

\subsubsection{Program structure constraints}

Let \(J_i\), \(S_i\), \(Q_i\), and \(C_i\) indicate that element \(i\) is, respectively, a jump, spin, step sequence, or choreographic sequence. For the complete composition-and-order problem, all seven jump and three spin slots are filled, together with one step and one choreographic sequence: \begin{equation}
\label{eq:3}
\begin{aligned}
\sum_{i\in\mathcal A_e}\sum_{j\in\mathcal P}J_ix_{ij}&=7,
&\qquad \sum_{i\in\mathcal A_e}\sum_{j\in\mathcal P}S_ix_{ij}&=3, \\
\sum_{i\in\mathcal A_e}\sum_{j\in\mathcal P}Q_ix_{ij}&=1,
&\qquad \sum_{i\in\mathcal A_e}\sum_{j\in\mathcal P}C_ix_{ij}&=1.
\end{aligned}
\end{equation}

In a fixed-composition reorder, these four equalities are replaced by exact element counts. If \(m_{ei}\) is the observed number of occurrences of element \(i\) in event \(e\), then \begin{equation}
\label{eq:4}
\sum_{j\in\mathcal P}x_{ij}=m_{ei} \qquad\text{for every observed element }i.
\end{equation}

\subsubsection{Jump constraints}

Let \(\mathrm{Ax}_i\) indicate that element \(i\) contains an Axel jump. Every program must contain at least one such element: \begin{equation}
\label{eq:5}
\sum_{i\in\mathcal A_e}\sum_{j\in\mathcal P}\mathrm{Ax}_ix_{ij}\ge 1.
\end{equation}

Let \(K_i\), \(R_i\), and \(T_i\) indicate, respectively, a combination or sequence, a jump sequence, and a three-jump combination or sequence. According to the rules, their limits are \begin{equation}
\label{eq:6}
\begin{gathered}
\sum_{i\in\mathcal A_e}\sum_{j\in\mathcal P}K_ix_{ij}\le 3, \\
\sum_{i\in\mathcal A_e}\sum_{j\in\mathcal P}R_ix_{ij}\le 1, \\
\sum_{i\in\mathcal A_e}\sum_{j\in\mathcal P}T_ix_{ij}\le 1.
\end{gathered}
\end{equation}

Combination and sequence legality is enforced during prior repertoire generation using the event-season rules, including the rules regarding Axel-type jumps. An Euler is admitted only as the middle jump of a three-jump combination. The following Euler restriction applies across the complete program: \begin{equation}
\label{eq:7}
\sum_{i \in \mathcal{A}_e} \sum_{j \in \mathcal{P}} E_i x_{ij} \leq 1,
\end{equation} where \(E_i\) indicates that element \(i\) contains an Euler construction.

The next set of inequalities restricts the difficult jumps. Let \(n_{it}\) be the number of occurrences of jump type \(t\) in element \(i\), and let \(\mathcal T_{2+}\) contain the double, triple, and quadruple jump types. No such jump type may occur more than twice in the program: \begin{equation}
\label{eq:8}
\sum_{i\in\mathcal A_e}\sum_{j\in\mathcal P}n_{it}x_{ij}\le 2,\qquad t\in\mathcal T_{2+}.
\end{equation}

Repetition of triple and quadruple jumps is subject to additional limits. Denote by \(\mathcal T_{3+}\) the set of triple and quadruple jump types, and let \(\mathcal T_4\subseteq\mathcal T_{3+}\) contain only the quadruple types. The binary variable \(h_t\) permits a second occurrence of jump type \(t\): \begin{equation}
\label{eq:9}
\sum_{i\in\mathcal A_e}\sum_{j\in\mathcal P}n_{it}x_{ij}\le 1+h_t,\qquad t\in\mathcal T_{3+}.
\end{equation} At most two triple or quadruple types may receive this permission, and at most one of them may be a quadruple: \begin{equation}
\label{eq:10}
\sum_{t\in\mathcal T_{3+}}h_t\le 2,\qquad \sum_{t\in\mathcal T_4}h_t\le 1.
\end{equation}

These constraints govern whether repetition is legal. A separate set of constraints applies the scoring reduction that arises when both occurrences of a repeated triple or quadruple are solo jumps. For each \(t\in\mathcal T_{3+}\), let \(\mathcal A_t^{solo}\subseteq\mathcal A_e\) contain the available solo jumps of type \(t\). The binary variable \(z_{ij}\) marks element \(i\) at position \(j\) as the later solo occurrence: \begin{equation}
\label{eq:11}
z_{ij}\le x_{ij},\qquad z_{ij}\le \sum_{i'\in\mathcal A_t^{solo}}\sum_{k\in\mathcal P:k<j}x_{i'k}.
\end{equation} The first inequality requires the marked element to be selected, while the second ensures that an earlier selected solo jump is of the same type. To make these work, one should also introduce constraints such that no occurrence is marked when the type appears at most once as a solo jump, while exactly one is marked when it appears twice: \begin{equation}
\label{eq:12}
\begin{gathered}
2\sum_{i\in\mathcal A_t^{solo}}\sum_{j\in\mathcal P}z_{ij}\le\sum_{i\in\mathcal A_t^{solo}}\sum_{j\in\mathcal P}x_{ij}, \\
\sum_{i\in\mathcal A_t^{solo}}\sum_{j\in\mathcal P}x_{ij}-\sum_{i\in\mathcal A_t^{solo}}\sum_{j\in\mathcal P}z_{ij}\le1.
\end{gathered}
\end{equation}

Because a jump type can occur at most twice, these constraints help place the 70\% reduction on the later occurrence when both are solo.

\subsubsection{Spin, step, and choreographic sequence constraints}

Let \(CS_i\), \(FS_i\), and \(OS_i\) indicate a combination spin, flying spin, and one-position spin. The three-spin equality \eqref{eq:3} is supplemented by \begin{equation}
\label{eq:13}
\begin{gathered}
\sum_{i\in\mathcal A_e}\sum_{j\in\mathcal P}CS_ix_{ij}\ge 1, \\
\sum_{i\in\mathcal A_e}\sum_{j\in\mathcal P}FS_ix_{ij}\ge 1, \\
\sum_{i\in\mathcal A_e}\sum_{j\in\mathcal P}OS_ix_{ij}\ge 1.
\end{gathered}
\end{equation}

Note that the category indicators can overlap: a flying combination spin counts toward both the flying and combination requirements. For each full spin abbreviation \(g\) (determined after removing its level set by the technical panel), let \(\mathcal A_e^g\subseteq\mathcal A_e\) contain the available spins with that abbreviation. Uniqueness is then imposed as \begin{equation}
\label{eq:14}
\sum_{i\in\mathcal A_e^g}\sum_{j\in\mathcal P}x_{ij}\le 1\qquad\text{for every spin type }g.
\end{equation}

\subsubsection{Second half bonus and repeated solo jumps}

The second half bonus applies only to jumps that begin after the bonus boundary inferred from protocol marks and belong to the final three jump elements in the program. To identify the latter, denote by \(N_j=\sum_{i\in\mathcal A_e}\sum_{k\in\mathcal P:k>j}J_ix_{ik}\) the number of selected jumps after position \(j\). Since a program contains at most seven jump elements, \(M = 7\) is a valid upper bound. The binary variable \(b_j\) equals 1 when no more than two selected jumps remain after position \(j\), thus identifying the corresponding positions: \begin{equation}
\label{eq:15}
N_j+Mb_j\le2+M,\qquad N_j+Mb_j\ge3.
\end{equation}

The fixed indicator \(\ell_{ij}\) equals one when element \(i\) is a jump and position \(j\) lies at or beyond the program-specific bonus boundary. A selected element therefore receives the bonus when \(x_{ij}\), \(b_j\), and \(\ell_{ij}\) all equal one. The variable \(w_{ij}\) records this condition: \begin{equation}
\label{eq:16}
\begin{gathered}
w_{ij}\le x_{ij},\qquad w_{ij}\le b_j,\qquad w_{ij}\le \ell_{ij}, \\
w_{ij}\ge x_{ij}+b_j+\ell_{ij}-2,\qquad i\in\mathcal A_e,\ j\in\mathcal P.
\end{gathered}
\end{equation}

When a repeated solo triple or quadruple also receives the bonus, \(u_{ij}\) records the simultaneous application of the bonus and the 70\% repeated-jump reduction: \begin{equation}
\label{eq:17}
\begin{gathered}
u_{ij}\le w_{ij},\qquad u_{ij}\le z_{ij},\qquad u_{ij}\ge w_{ij}+z_{ij}-1, \\
i\in\mathcal A_e^{solo,3+},\qquad j\in\mathcal P.
\end{gathered}
\end{equation}

Therefore, the model awards the bonus only to eligible jumps in the second half and among the program's final three jump elements. The additional variable \(u_{ij}\) preserves the official order of valuation and rounding when the bonus and repeated solo reduction apply together. The second occurrence of a solo jump receives the rounded 70\% value, and a late repeated solo receives the 1.1 factor on that reduced value.

\subsection{Dynamic model: carryover after severe errors and accumulated load}

Element positions enter the technical adjustment prediction model, but position alone does not describe the route into that position. To address this issue, the dynamic model adds two decaying states. The first one records exposure to earlier severe execution errors. The second one permits accumulated physical demand to enter the computation given a specified set of element loads.

Let \(F_{ij}\in[0,1]\) be the predicted probability of a severe execution error for element \(i\) at position \(j\). Denote by \(G_j\) the expected severe-failure exposure immediately before that position. The state evolves as follows:

\begin{equation}
\label{eq:18}
\begin{gathered}
G_1=0, \\
G_{j+1}=\rho\left(G_j+\sum_{i\in\mathcal A_e}F_{ij}x_{ij}\right),\qquad j=1,\ldots,11.
\end{gathered}
\end{equation}

In Equation \eqref{eq:18}, \(\rho\in[0,1)\) governs how much error exposure carries over between successive elements. The exposure from position \(j\) is first discounted on entry to position \(j+1\), using the same convention in calibration and optimization. I evaluate a grid from 0 to 0.95 in increments of 0.05, estimate the residual relationship on the earlier 80\% of the calibration period, and choose the value with the lowest RMSE in the latest 20\%.

Physical load requires a different treatment because the result books contain neither physiological measurements nor common load scales. Let \(L_i^{(v)}\ge0\) denote the load assigned to element \(i\) under profile \(v\), and let \(H_j^{(v)}\) be the accumulated load immediately before position \(j\):

\begin{equation}
\label{eq:19}
\begin{gathered}
H_1^{(v)}=0, \\
H_{j+1}^{(v)}=\rho_v\left(H_j^{(v)}+\sum_{i\in\mathcal A_e}L_i^{(v)}x_{ij}\right),\qquad j=1,\ldots,11.
\end{gathered}
\end{equation}

Here, \(v\) indexes a pre-specified load profile, and \(\rho_v\in[0,1)\) is its decay between successive elements. In Equation \eqref{eq:19}, the load of an element first reaches the next element after one decay step and then declines unless later elements add to the state. The same twelve elements can therefore produce different cumulative exposure under different element ordering.

For supplied parameters, the dynamic model maximizes the objective in Equation \eqref{eq:20} subject to constraints \eqref{eq:2}-\eqref{eq:17}:

\begin{equation}
\label{eq:20}
\max\; MainScore(x,w,z,u)-\gamma\sum_{j\in\mathcal P}G_j-\lambda_v\sum_{j\in\mathcal P}H_j^{(v)}.
\end{equation}

Here, \(\gamma\ge0\) is the calibrated TES penalty per unit of expected failure exposure, and \(\lambda_v\ge0\) converts one unit of accumulated load under profile \(v\) into TES points. Conditional on the element loads, decay, and conversion coefficient, the optimization is exact.

I estimate \(\gamma\) using residuals produced during chronological validation of the technical adjustment model. Let \(r_{ej}\) denote the prediction residual for position \(j\) in a training program \(e\) from one of the five predicted blocks. After selecting \(\rho\), I calculate \(G_{ej}\) from severe failures at earlier positions and estimate the OLS regression \[
r_{ej}=\alpha+\beta G_{ej}+\varepsilon_{ej},
\] where \(\alpha\) is the intercept, \(\beta\) measures the association between exposure to earlier severe errors and the current residual, and \(\varepsilon_{ej}\) is the remaining error. A negative \(\widehat\beta\) means that greater exposure to earlier severe errors is associated with a lower score relative to prediction. I therefore first set \(\gamma\) to \(\max(0,-\widehat\beta)\). This estimate is slightly reduced when few elements in the calibration data followed an earlier severe failure event . It would be reduced further if the mean implied penalty across validation programs exceeded 5 points or its 95th percentile exceeded 10 points. Neither threshold is exceeded, so the latter adjustment does not change the reported coefficient (Appendix Table~\ref{tab:a2}).

For severe failures, calibration uses observed executed programs. However, the protocols cannot identify the load profile, decay, and conversion coefficient separately. Thus, I test whether residuals support a negative load association under the eight fixed profiles (Appendix Table~\ref{tab:a3}). Each profile is evaluated in three specifications using the same training and validation samples: carryover from severe errors alone, accumulated load alone, and both mechanisms together. The decay for severe errors remains fixed at its selected value, whereas load decay is evaluated separately for the load-only and joint specifications. The penalty coefficients are constrained to be nonnegative, so either state may not increase the predicted score. I also examine a more flexible specification with separate load coefficients for jumps of different difficulty, the additional load assigned to Axels, spins, steps, and choreography.

\subsection{Evaluation design}

Both models are MILPs. I solve the main model for all the programs in the dataset and evaluate the dynamic model on the holdout. Optimized and observed layouts are scored on the same expected technical scale combining nominal BV and predicted technical adjustment, with the second-half bonus and repetition reduction calculated from predicted credited BV. The primary outcome is the estimated gain under the model, namely, the difference between the optimized expected technical score and the expected score of the observed layout.

In addition, I calculate the same difference against submitted planned layouts when they are available. Dynamic model comparisons use the estimated coefficients for the accumulated load and severe errors. The selected layouts are also scored on the main-model scale.

As a secondary descriptive comparison, I also subtract the recorded TES from the optimized expected score. This difference combines a model expectation with actual day-specific execution, technical calls, falls, and downgrades.

\subsection{Robustness checks}

To examine how execution prediction and athlete history change the recommended program, the analysis compares three optimization problems. Candidate elements and composition rules remain fixed, but each objective assigns a different score to placing an element in a given position. Official BV, including the second-half bonus and repetition reduction, defines the first objective. The second adds population-level predictions based on element and competition characteristics but excludes the athlete's performance history. Finally, the main model incorporates that history into the predictions.

Each optimization produces a recommended program. For comparison, all three recommendations are scored using predictions of the main model. Since the main model selects the program that maximizes these predictions, it necessarily obtains the highest score on this scale (apart from solver tolerance). Therefore, these differences show how additional scoring information changes program selection.

Next, optimization may favor candidates whose predicted values are unusually high because of estimation error \citep{smithOptimizersCurseSkepticism2006}. To assess whether sampling variation materially changes the recommendations, I construct 12 perturbations by drawing with replacement from the calibration events that precede the holdout. For every combination of element family and program position, the change in the mean cross-fitted technical-adjustment residual is added to the corresponding predicted adjustment. Element families distinguish triple and quadruple solo jumps and combinations, lower-rotation jumps, spins, and step or choreographic sequences.

The perturbation procedure uses a subset of the primary 2,500-program holdout. To cover the full range of results, I divide these programs into five equal groups by their original main model delta and three event categories: major international events, national or local events identified from their names, and other events. Selecting 15 programs at random from each of the 15 combinations gives a sample of 225, and every sampled program is re-optimized under each of the 12 perturbations. For each solution, I record whether its element composition and exact order match the original recommendation; scoring it with the original predictions from the score model gives the score loss relative to the original optimum.

Further, the BV optimization introduced above can also be evaluated without predicted execution. In the comparison of all three objectives, I score its recommended layout with predictions from the main model. I also compare the same layout with the observed program on the BV scale, applying official BV, the bonus for the second half, and the reduction for a repeated solo jump. This comparison shows how many nominal BV points the optimized composition and order add relative to the observed program.

Finally, recombining elements from several competitions could produce a program more difficult than any complete program the skater recently performed. I therefore impose an additional limit on difficulty and run the optimization again with this additional constraint; the prediction models remain unchanged. Let \(\mathcal H_e\) contain the skater's complete programs in the same window of 730 days before event \(e\) that is used for candidate construction. The constraint for each event is

\[
BVScore_e(x,w,z,u)\le \max_{p\in\mathcal H_e}ActualBV_p,
\] where \(p\) indexes a complete prior program in \(\mathcal H_e\), \(BVScore_e\) is the selected program's nominal BV total, including bonus and repetition factors computed from nominal BV, and \(ActualBV_p\) is the credited base-value total of program \(p\). I score the constrained recommendation on the main model scale. Comparing it with the observed program gives the estimated gain that remains under the limit, while comparing it with the unconstrained recommendation shows how much expected score is sacrificed to satisfy the cap.

\section{Results}

\subsection{Descriptive statistics}

The sample runs from 1 August 2018 to 8 June 2024. Men account for 5,549 programs and women for 8,327. Program difficulty varies substantially: nominal BV rises from 36.08 points at the 10th percentile to 68.50 at the 90th (Table~\ref{tab:1}). Mean TES is close to mean nominal BV, although the difference between the two ranges from -8.71 to 8.57 between the same percentiles. A typical program contains two jump combinations or sequences and five triple attempts. At the same time, quadruple jumps remain uncommon in the sample, with a median of zero and a 90th percentile of one attempt.

\begin{table}[!htbp]
\centering
\caption{Descriptive statistics}
\label{tab:1}
\begingroup
\fontsize{10}{12}\selectfont
\begin{tabular}{@{}>{\RaggedRight\arraybackslash}p{\dimexpr0.34\linewidth-2\tabcolsep\relax}>{\RaggedLeft\arraybackslash}p{\dimexpr0.11\linewidth-2\tabcolsep\relax}>{\RaggedLeft\arraybackslash}p{\dimexpr0.11\linewidth-2\tabcolsep\relax}>{\RaggedLeft\arraybackslash}p{\dimexpr0.11\linewidth-2\tabcolsep\relax}>{\RaggedLeft\arraybackslash}p{\dimexpr0.11\linewidth-2\tabcolsep\relax}>{\RaggedLeft\arraybackslash}p{\dimexpr0.11\linewidth-2\tabcolsep\relax}>{\RaggedLeft\arraybackslash}p{\dimexpr0.11\linewidth-2\tabcolsep\relax}@{}}
\toprule
Variable & n & Mean & SD & Median & p10 & p90 \\
\midrule
Segment score & 13,876 & 105.53 & 30.63 & 102.85 & 67.91 & 146.78 \\
TES & 13,876 & 51.39 & 16.86 & 49.73 & 31.01 & 74.01 \\
Nominal program BV & 13,876 & 51.81 & 12.58 & 51.24 & 36.08 & 68.50 \\
TES minus nominal program BV & 13,876 & -0.42 & 7.05 & -0.90 & -8.71 & 8.57 \\
Mean individual GOE & 13,876 & 0.05 & 0.44 & -0.02 & -0.43 & 0.63 \\
Jump combinations or sequences & 13,876 & 2.34 & 0.75 & 2.00 & 1.00 & 3.00 \\
Triple jump attempts & 13,876 & 4.80 & 2.02 & 5.00 & 2.00 & 7.00 \\
Quadruple jump attempts & 13,876 & 0.29 & 0.78 & 0.00 & 0.00 & 1.00 \\
\bottomrule
\end{tabular}
\par\smallskip\begin{minipage}{\linewidth}\footnotesize \emph{Notes:} Scores and BV are in points; jump counts are per program. Mean individual GOE averages the untrimmed means of the judges' GOEs across elements.\end{minipage}
\endgroup
\end{table}

\FloatBarrier

\subsection{Predictive models}

Table~\ref{tab:2} reports the goodness-of-fit characteristics of the three models used in the optimization. The predictive models perform similarly in the expanding windows and the holdout. For technical adjustment, \(R^2\) rises from 0.351 to 0.365 and MAE falls from 0.686 to 0.654. The model therefore transfers to later competitions without a loss of accuracy, although an RMSE of about one point per element leaves substantial uncertainty around individual predictions. Among the predictors, the skater's prior technical adjustment for the same element accounts for 34.02\% of the gain importance. Total and maximum jump rotations together account for another 23.86\%, while no other predictor exceeds 10\% (Appendix Table~\ref{tab:a4}).

The credited BV adjustment model has a lower explanatory power, with a holdout \(R^2\) of 0.224, and a holdout MAE of 0.227 points. The severe execution error model has a holdout AUC of 0.862 with the mean holdout predicted probability of 17.9\%, which is close to the observed frequency of 18.4\%. Appendix Table~\ref{tab:a2} reports its probability calibration and the estimated carryover after earlier severe execution errors.

\begin{table}[!htbp]
\centering
\caption{Prediction performance}
\label{tab:2}
\begingroup
\fontsize{10}{12}\selectfont
\par\vspace{0.6em}\noindent \textbf{Panel A. Continuous outcomes}\par\smallskip
\begin{tabular}{@{}>{\RaggedRight\arraybackslash}p{\dimexpr0.25\linewidth-2\tabcolsep\relax}>{\RaggedRight\arraybackslash}p{\dimexpr0.27\linewidth-2\tabcolsep\relax}>{\RaggedLeft\arraybackslash}p{\dimexpr0.14\linewidth-2\tabcolsep\relax}>{\RaggedLeft\arraybackslash}p{\dimexpr0.115\linewidth-2\tabcolsep\relax}>{\RaggedLeft\arraybackslash}p{\dimexpr0.115\linewidth-2\tabcolsep\relax}>{\RaggedLeft\arraybackslash}p{\dimexpr0.11\linewidth-2\tabcolsep\relax}@{}}
\toprule
Outcome & Data & Observations & RMSE & MAE & $R^2$ \\
\midrule
Technical adjustment & Expanding window validation & 111,240 & 1.093 & 0.686 & 0.351 \\
Technical adjustment & Holdout & 33,012 & 1.035 & 0.654 & 0.365 \\
Credited BV adjustment & Expanding window validation & 111,240 & 0.541 & 0.255 & 0.209 \\
Credited BV adjustment & Holdout & 33,012 & 0.502 & 0.227 & 0.224 \\
\bottomrule
\end{tabular}
\par\vspace{0.6em}\noindent \textbf{Panel B. Severe execution errors}\par\smallskip
\begin{tabular}{@{}>{\RaggedRight\arraybackslash}p{\dimexpr0.4\linewidth-2\tabcolsep\relax}>{\RaggedLeft\arraybackslash}p{\dimexpr0.17\linewidth-2\tabcolsep\relax}>{\RaggedLeft\arraybackslash}p{\dimexpr0.14\linewidth-2\tabcolsep\relax}>{\RaggedLeft\arraybackslash}p{\dimexpr0.145\linewidth-2\tabcolsep\relax}>{\RaggedLeft\arraybackslash}p{\dimexpr0.145\linewidth-2\tabcolsep\relax}@{}}
\toprule
Evaluation & Observations & AUC & Log loss & Brier score \\
\midrule
Expanding window validation & 111,240 & 0.864 & 0.325 & 0.105 \\
Holdout & 33,012 & 0.862 & 0.333 & 0.107 \\
\bottomrule
\end{tabular}
\par\smallskip\begin{minipage}{\linewidth}\footnotesize \emph{Notes:} Observations are individual elements. RMSE and MAE are in points.\end{minipage}
\endgroup
\end{table}

\FloatBarrier

\subsection{Candidate sets and optimization results}

Joint element selection and ordering is feasible for all 11,415 programs with a candidate set capable of forming a legal program, including 2,500 in the holdout. Where the historical content cannot support composition choice, the analysis holds the observed list of elements fixed and optimizes its order. This produces another 2,259 feasible solutions; 202 observed element lists violate at least one rule and cannot be made feasible by reordering elements. Overall, 2,741 of the 2,751 holdout programs produce a feasible solution (Table~\ref{tab:3}); all 2,500 primary problems are solved to optimality under both the main and dynamic models (Table~\ref{tab:3}).

The central result is that in the primary holdout, optimized layouts have expected technical scores that are, on average, 8.25 points higher than those of the observed layouts (Table~\ref{tab:3}). The standard deviation of 6.48 points reveals considerable variation across programs. Including programs for which only the order can change lowers the holdout mean from 8.25 to 7.70 points (Table~\ref{tab:3}). Across all 13,674 feasible programs, including those used for estimation, the mean difference is 6.66 points. Reordering alone yields smaller differences, averaging 1.97 points for programs without prior history. These results show that just rearranging existing content can increase expected technical scores, although comparing these groups does not isolate the additional benefit of element selection.

\begin{table}[!htbp]
\centering
\caption{Optimization results across samples and models}
\label{tab:3}
\begingroup
\fontsize{9}{11}\selectfont
\begin{tabular}{@{}>{\RaggedRight\arraybackslash}p{\dimexpr0.34\linewidth-2\tabcolsep\relax}>{\RaggedRight\arraybackslash}p{\dimexpr0.1\linewidth-2\tabcolsep\relax}>{\RaggedLeft\arraybackslash}p{\dimexpr0.1\linewidth-2\tabcolsep\relax}>{\RaggedLeft\arraybackslash}p{\dimexpr0.1\linewidth-2\tabcolsep\relax}>{\RaggedLeft\arraybackslash}p{\dimexpr0.09\linewidth-2\tabcolsep\relax}>{\RaggedLeft\arraybackslash}p{\dimexpr0.08\linewidth-2\tabcolsep\relax}>{\RaggedLeft\arraybackslash}p{\dimexpr0.09\linewidth-2\tabcolsep\relax}>{\RaggedLeft\arraybackslash}p{\dimexpr0.1\linewidth-2\tabcolsep\relax}@{}}
\toprule
Sample and optimization & Model & Programs & Feasible & Mean (points) & SD (points) & Median (points) & Positive difference (\%) \\
\midrule
Holdout: element selection and order & main & 2,500 & 2,500 & 8.25 & 6.48 & 7.31 & 94.6\% \\
Holdout: element selection and order & dynamic & 2,500 & 2,500 & 8.54 & 6.39 & 7.56 & 95.4\% \\
Holdout: all programs & main & 2,751 & 2,741 & 7.70 & 6.44 & 6.56 & 95.0\% \\
Full sample: all programs & main & 13,876 & 13,674 & 6.66 & 6.25 & 5.22 & 94.1\% \\
Full sample: element selection and order & main & 11,415 & 11,415 & 7.59 & 6.44 & 6.59 & 92.9\% \\
Full sample: order only, no history & main & 2,437 & 2,235 & 1.97 & 0.78 & 1.94 & 100.0\% \\
Full sample: order only, historical candidate set infeasible & main & 24 & 24 & 1.11 & 0.81 & 0.89 & 100.0\% \\
\bottomrule
\end{tabular}
\par\smallskip\begin{minipage}{\linewidth}\footnotesize \emph{Notes:} Differences are optimized minus observed scores, evaluated with the model in each row. Main and dynamic scores use different objectives. For the 2,500 optimizations allowing changes in content and order, dynamic recommendations score 0.083 points below the main optimum on average when evaluated with the main model. The models select the same elements, including repetitions, in 91.1\% of cases and the same exact order in 1.04\%. Summary statistics use feasible programs.\end{minipage}
\endgroup
\end{table}

Protocol residuals support a small carryover effect after severe execution errors. The selected specification reduces RMSE from 1.0732 to 1.0683 (Appendix Table~\ref{tab:a2}). None of the eight tested load profiles produces an extra negative association between accumulated load and later execution. With the penalty constrained to be nonnegative, its estimate is zero both with and without carryover after severe execution errors (Appendix Table~\ref{tab:a3}). Therefore, under the profiles considered, adding accumulated load leaves validation RMSE unchanged.

The dynamic model yields a mean difference of 8.54 points relative to the observed layouts, using scores that incorporate carryover after severe execution errors (Table~\ref{tab:3}). When both recommendations are evaluated with the main model, the dynamic recommendation scores 0.083 points below the main optimum on average. Both models select the same elements in 91.1\% of the programs, while the exact order agrees in 1.04\%. Therefore, accounting for carryover changes ordering much more often than content, with little loss in expected technical score under the main model.

\FloatBarrier

\subsection{Robustness checks}

Programs selected using nominal BV alone retain most of the main model's estimated gain: 6.81 versus 8.25 points when both recommendations are evaluated with the main model (Table~\ref{tab:4}). After varying the predicted adjustments using residual shifts obtained by resampling calibration events, the selected elements remain unchanged in 95.7\% of cases, while the exact order is preserved in only 0.04\% (Appendix Table~\ref{tab:a5}). These alternative orders lose only 0.147 points on average under the original predictions, suggesting that element selection is relatively insensitive to the tested changes in predicted scores.

\begin{table}[!htbp]
\centering
\caption{Optimization results using base values and predicted technical scores}
\label{tab:4}
\begingroup
\fontsize{9}{11}\selectfont
\begin{tabular}{@{}>{\RaggedRight\arraybackslash}p{\dimexpr0.43\linewidth-2\tabcolsep\relax}>{\RaggedLeft\arraybackslash}p{\dimexpr0.1\linewidth-2\tabcolsep\relax}>{\RaggedLeft\arraybackslash}p{\dimexpr0.13\linewidth-2\tabcolsep\relax}>{\RaggedLeft\arraybackslash}p{\dimexpr0.09\linewidth-2\tabcolsep\relax}>{\RaggedLeft\arraybackslash}p{\dimexpr0.13\linewidth-2\tabcolsep\relax}>{\RaggedLeft\arraybackslash}p{\dimexpr0.12\linewidth-2\tabcolsep\relax}@{}}
\toprule
Score used for selection & Programs & Mean difference (points) & SD (points) & Median difference (points) & Positive difference (\%) \\
\midrule
Nominal BV only & 2,500 & 6.81 & 6.24 & 5.96 & 90.4\% \\
Expected technical score without athlete history & 2,500 & 7.72 & 6.46 & 6.77 & 93.2\% \\
Expected technical score with athlete history (main model) & 2,500 & 8.25 & 6.48 & 7.31 & 94.6\% \\
\bottomrule
\end{tabular}
\par\smallskip\begin{minipage}{\linewidth}\footnotesize \emph{Notes:} Every recommended program is evaluated with the main model; differences are recommended minus observed scores.\end{minipage}
\endgroup
\end{table}

When both layouts are scored using nominal BV, second half bonuses, and reductions for repeated solo jumps, the optimized layouts score 8.73 points higher on average (Table~\ref{tab:5}). Note that these are the same program recommendations as in the 6.81-point comparison in Table~\ref{tab:4}; only the evaluation changes, with no predicted adjustments included. Next, if the optimized difficulty is limited to that of the skater's hardest recent complete program, the mean difference under the main model is 5.20 points and is positive in 83.5\% of feasible comparisons. Thus, a positive average difference remains even when combining previously demonstrated elements cannot raise total nominal BV above that recent limit. Additionally, the mean difference is 7.02 points among the 537 holdout programs for which all observed elements appear in the candidate set (Table~\ref{tab:5}). In the remaining 1,963 programs, at least one observed element is absent from the candidate set, and thus the comparison involves an observed program that could not be selected by the algorithm.

The gains also vary with competitive level. Skaters with recent top six free-skate finishes at major events have a mean estimated gain of 10.36, compared with 7.99 for the remaining skaters (Appendix Table~\ref{tab:a6}). However, when programs are grouped by the recorded TES, the mean gain is lower in the highest tercile (7.73 points) than in the lowest (8.81 points).

Finally, the observed program may also differ from what the skater intended to perform. The 115 submitted plans provide a reference for comparing the recommendations with the intended content. Layouts generated by the main model exceed these plans by 4.73 points on average, in contrast with 8.25 points against observed holdout layouts (Table~\ref{tab:5}). Estimated differences are positive in 93.9\% of the comparisons with submitted plans, suggesting that, at least for this subsample, the result cannot be explained solely by deviations from planned content on competition day.

\begin{table}[!htbp]
\centering
\caption{Optimization results using BV scoring, a difficulty limit, and alternative reference programs}
\label{tab:5}
\begingroup
\fontsize{9}{11}\selectfont
\begin{tabular}{@{}>{\RaggedRight\arraybackslash}p{\dimexpr0.27\linewidth-2\tabcolsep\relax}>{\RaggedRight\arraybackslash}p{\dimexpr0.2\linewidth-2\tabcolsep\relax}>{\RaggedLeft\arraybackslash}p{\dimexpr0.1\linewidth-2\tabcolsep\relax}>{\RaggedLeft\arraybackslash}p{\dimexpr0.12\linewidth-2\tabcolsep\relax}>{\RaggedLeft\arraybackslash}p{\dimexpr0.08\linewidth-2\tabcolsep\relax}>{\RaggedLeft\arraybackslash}p{\dimexpr0.12\linewidth-2\tabcolsep\relax}>{\RaggedLeft\arraybackslash}p{\dimexpr0.11\linewidth-2\tabcolsep\relax}@{}}
\toprule
Comparison & Evaluation of both layouts & Programs & Mean difference (points) & SD (points) & Median difference (points) & Positive difference (\%) \\
\midrule
Selection using BV & BV, bonuses, repetition reductions & 2,500 & 8.73 & 7.03 & 7.87 & 94.4\% \\
Main model with recent difficulty limit & Main model predictions & 2,477 & 5.20 & 6.18 & 4.35 & 83.5\% \\
Main model: all observed elements available & Main model predictions & 537 & 7.02 & 5.18 & 5.73 & 100.0\% \\
Main model: some observed elements unavailable & Main model predictions & 1,963 & 8.59 & 6.75 & 7.72 & 93.1\% \\
Main model: submitted plans as the reference & Main model predictions & 115 & 4.73 & 4.78 & 2.98 & 93.9\% \\
\bottomrule
\end{tabular}
\par\smallskip\begin{minipage}{\linewidth}\footnotesize \emph{Notes:} Differences are optimized minus reference scores; references are observed programs in the first four rows and submitted plans in the last. The BV row evaluates the programs selected using BV in Table~\ref{tab:4} without execution predictions. The difficulty limit caps nominal BV, including bonus and repetition factors, at the skater's highest credited BV total in a complete program during the preceding 730 days.\end{minipage}
\endgroup
\end{table}

\FloatBarrier

\subsection{Case studies}

Two programs illustrate two possible routes to a higher expected technical score: through a higher BV or through all contributing factors (Table~\ref{tab:6}). For Adam Siao Him Fa at the 2024 European Championships, the main model changes two elements and reorders six. As a result, an 8.10-point increase in BV and a better bonus placement outweigh a 1.00-point decline in predicted technical adjustment. Using his submitted plan as the reference gives an estimate of 4.85 points, compared with 7.79 for the observed layout. This is consistent with changes in content contributing to the larger difference.

Tatsuya Tsuboi's program at the 2022 MK John Wilson Trophy undergoes a broader redesign under the main model. Six elements change and five are repositioned, while BV, predicted technical adjustment, and bonus placement all contribute positively (5.40, 2.02, and 1.02 points, respectively; see Table~\ref{tab:6}). Together, the cases show that the estimated gains can arise from changes in content and order in different proportions.

\begin{table}[!htbp]
\centering
\caption{Score decomposition and layout changes in two cases}
\label{tab:6}
\begingroup
\fontsize{9}{11}\selectfont
\begin{tabular}{@{}>{\RaggedRight\arraybackslash}p{\dimexpr0.18\linewidth-2\tabcolsep\relax}>{\RaggedLeft\arraybackslash}p{\dimexpr0.105\linewidth-2\tabcolsep\relax}>{\RaggedLeft\arraybackslash}p{\dimexpr0.105\linewidth-2\tabcolsep\relax}>{\RaggedLeft\arraybackslash}p{\dimexpr0.105\linewidth-2\tabcolsep\relax}>{\RaggedLeft\arraybackslash}p{\dimexpr0.065\linewidth-2\tabcolsep\relax}>{\RaggedLeft\arraybackslash}p{\dimexpr0.125\linewidth-2\tabcolsep\relax}>{\RaggedLeft\arraybackslash}p{\dimexpr0.075\linewidth-2\tabcolsep\relax}>{\RaggedLeft\arraybackslash}p{\dimexpr0.105\linewidth-2\tabcolsep\relax}>{\RaggedLeft\arraybackslash}p{\dimexpr0.135\linewidth-2\tabcolsep\relax}@{}}
\toprule
Case and reference & Reference score & Optimized score & Difference & BV & Technical adjustment & Bonus & Elements changed & Elements repositioned \\
\midrule
Siao Him Fa: observed & 100.47 & 108.27 & 7.79 & 8.10 & -1.00 & 0.69 & 2 & 6 \\
Siao Him Fa: submitted & 103.41 & 108.27 & 4.85 & 5.10 & -1.11 & 0.86 & 2 & 6 \\
Tsuboi: observed & 74.47 & 82.91 & 8.44 & 5.40 & 2.02 & 1.02 & 6 & 5 \\
\bottomrule
\end{tabular}
\par\smallskip\begin{minipage}{\linewidth}\footnotesize \emph{Notes:} The cases are Adam Siao Him Fa at the 2024 European Championships and Tatsuya Tsuboi at the 2022 MK John Wilson Trophy. Scores are expected technical scores from the main model. Differences are optimized minus reference scores. Calculations use unrounded scores.\end{minipage}
\endgroup
\end{table}

\FloatBarrier
\section{Discussion}

Program construction in figure skating offers several ways to increase the expected technical score: changing the elements and combinations by choosing from the known repertoire, rearranging them, and also learning new, more difficult moves. The main model considers the first two options together. Its estimated difference of 8.25 points is substantial: for perspective, consecutive finishers among the 24 finalists in men's singles at the 2026 Olympics were separated by 3.88 points on average, while fourth-placed Junhwan Cha missed the bronze medal by just 0.98 points \citep{OlympicWinterGames}. Nevertheless, the practical meaning of the estimated gain depends on the content available to the skater and the feasibility of the proposed order.

This study develops the empirical formulation of the routine construction problem examined by \citet{koppelSkiingEasyGymnastics2022}. Their analysis assumes that athletes perform each available skill with a known, fixed execution deduction. Here, historical performances provide the demonstrated repertoire and estimates of technical adjustments that vary across athletes and elements along with their positions. Furthermore, the dynamic formulation also permits earlier content to affect later element scores. The main contribution of the paper is the optimization framework that selects and orders elements to form a complete program, maximizing expected technical score under the composition rules. Coaches and choreographers can assess these recommendations using actual data from practice sessions and their knowledge of the athlete. Where alternative orders have similar expected technical scores, musical phrasing, preferred transitions, and recovery needs can guide the eventual choice.

\subsection{Limitations, further research, and practical implementation}

The principal limitation is that redesigned programs have not been performed. Chronological evaluation tests prediction on later observed performances, while in optimization comparison, one has to score alternative layouts using the fitted model. Changing an element's position also changes the surrounding program, which may affect execution in ways that the predictors do not capture. A skater's condition and confidence at a particular competition may affect both element placement and execution, but these factors are not directly recorded in the protocols. Therefore, testing redesigned programs would help establish how well the estimated position effects transfer to new layouts.

Next, the limitation is that the main model assigns a predicted score to each element and position without conditioning on the other elements selected for that program. While the dynamic model represents specified influences of earlier content and errors, other interactions remain unmodeled, which leaves room for further improvement.

Also, prediction errors can affect both the selected layout and its estimated gain. The technical adjustment model explains approximately one third of the observed variation and has an RMSE close to one point per element. Considerable variation therefore remains unexplained. I assess the implications for program choice through the sensitivity analysis, which shows that element selection is stable under the tested changes in predicted scores. Still, improving predictive quality remains an important direction for further research, potentially through information on current training form and alternative model specifications. One possible approach to addressing the consequences of prediction errors for program choice is Smart ``Predict, then Optimize'', which incorporates the optimization problem into predictor training \citep{SmartPredictThen}. Applying this approach would require accounting for the limited information in competition protocols, which record execution only for the elements and positions actually performed.

Past performances may also provide an incomplete picture of skaters' current capabilities. For instance, an element attempted months earlier may no longer be available because of injury, loss of confidence, lack of conditioning, or changes in technique. Conversely, newly learned elements may not yet appear in competition protocols. The window of 730 days balances recency and coverage, but the useful horizon can differ between skaters.

Even when the selected content suits the skater's current capabilities, the total segment score also depends on PCS and separate deductions, which remain outside the objective. The predicted technical adjustment includes both panel GOE and changes in credited BV caused by technical calls. Extending the objective to the full segment score would require predictions for PCS and deductions, while distinguishing these additional outcomes from the effect of errors already captured in TES.

Choreography imposes further complications. An optimal layout can satisfy the encoded technical rules yet be difficult to connect or perform to the intended music; it may also reduce PCS. Moreover, the suitability of the layout for a specific athlete may depend on the skaters' embodiment of artistry \citep{jiGlidingEdgeIron2022}. Separate linear constraints could therefore exclude impractical transitions or reserve positions for musical structure and recovery.

Speaking about TES, bonus eligibility introduces a further timing limitation: it depends on elapsed time, which the model approximates with a positional boundary inferred from protocol marks. This boundary stays fixed when the program is rearranged, but a different order may change whether a jump begins in the second half. Planned element timing data would allow bonus eligibility and recovery intervals to be evaluated in elapsed time.

The dynamic model takes into account the path into an element, which the position alone cannot describe. Earlier severe execution errors are associated with a small reduction in later performance compared with the main model's predictions. Choking under pressure is one possible mechanism: a mistake may disrupt concentration or confidence \citep{baumeisterReviewParadoxicalPerformance1986}. The protocols contain no direct measure of psychological pressure, and the threshold used to define a severe execution error is based on the mean of the individual GOEs. The modest improvement in validation metrics supports retaining carryover as an extension whose psychological interpretation requires further investigation.

Across the eight specified load profiles, the estimated nonnegative penalty is zero, and adding load leaves validation RMSE unchanged. The result persists when load is calibrated without severe error carryover; therefore, the competition between the two states does not by itself explain the zero coefficient. Note that these findings only concern the profiles and calibration considered, and several features of the data could contribute to the positive unrestricted load associations. First, coaches choose which demanding elements a skater attempts and where they appear, so more demanding observed programs may also be performed by skaters in better current condition. Second, element position and athlete history may also absorb some average deterioration, leaving limited extra variation for the load state. These are potential explanations, and the present analysis cannot determine their relative importance. However, direct measurements could help refine the element loads. Physiological assessment in figure skating includes measurements of heart rate and blood lactate \citep{vescoviPhysiologyPhysiologicalAssessment2018}. Repeated recording, combined with element timings and ratings of perceived exertion, could inform the loads for individual skaters. Collected psychological data could also help distinguish physical fatigue from responses to earlier errors.

Cycling applications point to the importance of connecting optimization with athlete measurements and coaching practice \citep{boilletIndividualizedOptimalStrategy2024, cooperProject4052026}. A similar collaboration in figure skating would allow coaching staff to select recommendations for training and compare them with existing programs over repeated performances. The practical implementation can involve restricting or extending candidate sets and order of elements, accounting for injuries, transitions, spin placement, music, and available recovery time by imposing additional constraints and modifying the objective function. The expected scores for newly learned elements can be assessed through repeated attempts during practice sessions. Preparation time may further restrict the changes that are practical before a competition. The model could limit the number of elements replaced or repositioned relative to the skater's current program. Such limits would allow coaches to compare modest program revisions with more extensive redesigns, and a set of extra constraints could account for the time needed to rehearse new elements or transitions and adapt choreography.

Competition circumstances may also justify a different objective. For instance, a skater protecting a lead after the short program may place more weight on avoiding a poor score, while one needing an exceptional performance may accept more risk. Such choices can be supported by changing an objective function or adding additional constraints. However, objectives based on ranking or medal probabilities would require incorporating estimates of rivals' performances into the modeling framework.

Finally, the results apply to the senior singles sample and its historical scoring rules. Therefore, future applications must update both rule constraints and score conversion when the rules change \citep{internationalskatingunionSpecialRegulationsTechnical2024}. The same argument applies when using the model for juniors or other disciplines. Other judged sports such as gymnastics, diving, freestyle skiing, and snowboarding also involve selecting technical content and order under composition rules. Applying the approach in these cases would require different scoring constraints and execution estimates, with attention to each sport's judging and opportunities to change the plan during performance.

\section{Conclusion}

This paper presents a framework for selecting and ordering technical elements of a complete free skate using information from a skater's past performances. Across the programs examined, changes in content and order produce substantial differences in expected technical score within the demonstrated repertoire. In the dynamic model, severe error carryover often changes the preferred order while leaving the selected content unchanged.

The resulting layouts provide concrete alternatives to consider before time is committed to preparation and rehearsal. As information from training and additional practical constraints become available, the same framework could support program choices more closely tailored to the athlete's current capabilities and the demands of a particular competition.

\section*{Funding}

Support from the Basic Research Program of HSE University is gratefully acknowledged (HSE-BR-2025-082).

\section*{Declaration of generative AI and AI-assisted technologies in the writing process}

GPT-5.6 Sol was used to assist throughout manuscript preparation. After using this tool, the author reviewed and edited the content as needed and takes full responsibility for the content of this work.

\printbibliography[title={References}]

\clearpage
\setcounter{table}{0}
\renewcommand{\thetable}{A\arabic{table}}
\section*{Appendix}
\begin{table}[!htbp]
\centering
\caption{Candidate elements and coverage under alternative historical windows}
\label{tab:a1}
\begingroup
\fontsize{10}{12}\selectfont
\begin{tabular}{@{}>{\RaggedRight\arraybackslash}p{\dimexpr0.22\linewidth-2\tabcolsep\relax}>{\RaggedLeft\arraybackslash}p{\dimexpr0.16\linewidth-2\tabcolsep\relax}>{\RaggedLeft\arraybackslash}p{\dimexpr0.16\linewidth-2\tabcolsep\relax}>{\RaggedLeft\arraybackslash}p{\dimexpr0.16\linewidth-2\tabcolsep\relax}>{\RaggedLeft\arraybackslash}p{\dimexpr0.15\linewidth-2\tabcolsep\relax}>{\RaggedLeft\arraybackslash}p{\dimexpr0.15\linewidth-2\tabcolsep\relax}@{}}
\toprule
Historical window & No prior elements (\%) & Mean candidates & Median candidates & Mean coverage (\%) & Complete coverage (\%) \\
\midrule
365 days & 20.7 & 15.35 & 17 & 60.8 & 10.5 \\
730 days & 17.6 & 18.57 & 20 & 65.5 & 14.7 \\
All prior history & 16.9 & 21.40 & 21 & 67.4 & 17.8 \\
\bottomrule
\end{tabular}
\par\smallskip\begin{minipage}{\linewidth}\footnotesize \emph{Notes:} All windows use 13,876 programs. Candidates are distinct elements from earlier appearances. Coverage is the share of distinct observed elements available historically, averaged across programs. The main window is 730 days.\end{minipage}
\endgroup
\end{table}

\begin{table}[!htbp]
\centering
\caption{Probability calibration and carryover after severe execution errors}
\label{tab:a2}
\begingroup
\fontsize{10}{12}\selectfont
\begin{tabular}{@{}>{\RaggedRight\arraybackslash}p{\dimexpr0.82\linewidth-2\tabcolsep\relax}>{\RaggedLeft\arraybackslash}p{\dimexpr0.18\linewidth-2\tabcolsep\relax}@{}}
\toprule
Quantity & Estimate \\
\midrule
Probability calibration intercept & 0.0944 \\
Probability calibration slope & 1.0195 \\
Mean predicted probability in the holdout (\%) & 17.9 \\
Observed severe error frequency in the holdout (\%) & 18.4 \\
Selected carryover decay $\rho$ & 0.80 \\
Validation RMSE, intercept only & 1.0732 \\
Validation RMSE, carryover model & 1.0683 \\
Carryover coefficient before correction ($\widehat\beta$) & -0.1667 \\
Final carryover penalty coefficient $\gamma$ & 0.1662 \\
Mean implied penalty per validation program & 1.0780 \\
95th percentile of the implied program penalty & 2.5438 \\
\bottomrule
\end{tabular}
\par\smallskip\begin{minipage}{\linewidth}\footnotesize \emph{Notes:} Severe errors have an untrimmed mean individual GOE of -2 or lower. RMSE and penalties are in points. RMSE uses temporal validation; the association and penalty are estimated using all training residuals. The correction multiplies the magnitude of the negative coefficient by \(n_G/(n_G+250)=0.9965\), where \(n_G\) counts observations following earlier errors (71,362 elements). The mean implied program penalty is below 5 points and its 95th percentile is below 10 points, so \(\gamma\) is not further reduced.\end{minipage}
\endgroup
\end{table}

\begin{table}[!htbp]
\centering
\caption{Element load profiles and calibration results}
\label{tab:a3}
\begingroup
\fontsize{10}{12}\selectfont
\par\vspace{0.6em}\noindent \textbf{Panel A. Jump load profiles}\par\smallskip
\begin{tabular}{@{}>{\RaggedRight\arraybackslash}p{\dimexpr0.32\linewidth-2\tabcolsep\relax}>{\RaggedLeft\arraybackslash}p{\dimexpr0.12\linewidth-2\tabcolsep\relax}>{\RaggedLeft\arraybackslash}p{\dimexpr0.12\linewidth-2\tabcolsep\relax}>{\RaggedLeft\arraybackslash}p{\dimexpr0.12\linewidth-2\tabcolsep\relax}>{\RaggedLeft\arraybackslash}p{\dimexpr0.14\linewidth-2\tabcolsep\relax}>{\RaggedLeft\arraybackslash}p{\dimexpr0.18\linewidth-2\tabcolsep\relax}@{}}
\toprule
Profile & Single & Double & Triple & Quadruple & Additional Axel load \\
\midrule
Moderate jump differences & 0.45 & 0.70 & 1.00 & 1.20 & 0.10 \\
Rotation based & 0.33 & 0.67 & 1.00 & 1.33 & 0.17 \\
Large jump differences & 0.25 & 0.55 & 1.00 & 1.60 & 0.25 \\
Lower nonjump loads & 0.33 & 0.67 & 1.00 & 1.33 & 0.17 \\
Higher nonjump loads & 0.33 & 0.67 & 1.00 & 1.33 & 0.17 \\
Small jump differences & 0.70 & 0.85 & 1.00 & 1.15 & 0.05 \\
Higher quadruple load & 0.20 & 0.45 & 1.00 & 2.00 & 0.30 \\
Nearly equal loads & 0.85 & 0.90 & 1.00 & 1.10 & 0.05 \\
\bottomrule
\end{tabular}
\par\vspace{0.6em}\noindent \textbf{Panel B. Other element loads and their association with prediction errors}\par\smallskip
\begin{tabular}{@{}>{\RaggedRight\arraybackslash}p{\dimexpr0.32\linewidth-2\tabcolsep\relax}>{\RaggedLeft\arraybackslash}p{\dimexpr0.11\linewidth-2\tabcolsep\relax}>{\RaggedLeft\arraybackslash}p{\dimexpr0.16\linewidth-2\tabcolsep\relax}>{\RaggedLeft\arraybackslash}p{\dimexpr0.2\linewidth-2\tabcolsep\relax}>{\RaggedLeft\arraybackslash}p{\dimexpr0.21\linewidth-2\tabcolsep\relax}@{}}
\toprule
Profile & Spin & Step sequence & Choreographic sequence & Load association coefficient \\
\midrule
Moderate jump differences & 0.40 & 0.55 & 0.45 & 0.063 \\
Rotation based & 0.50 & 0.75 & 0.55 & 0.060 \\
Large jump differences & 0.65 & 1.00 & 0.75 & 0.057 \\
Lower nonjump loads & 0.20 & 0.30 & 0.25 & 0.069 \\
Higher nonjump loads & 0.80 & 1.20 & 1.00 & 0.049 \\
Small jump differences & 0.55 & 0.75 & 0.60 & 0.052 \\
Higher quadruple load & 0.45 & 0.70 & 0.55 & 0.063 \\
Nearly equal loads & 0.90 & 1.00 & 0.90 & 0.042 \\
\bottomrule
\end{tabular}
\par\vspace{0.6em}\noindent \textbf{Panel C. Estimated penalties and validation error}\par\smallskip
\begin{tabular}{@{}>{\RaggedRight\arraybackslash}p{\dimexpr0.43\linewidth-2\tabcolsep\relax}>{\RaggedLeft\arraybackslash}p{\dimexpr0.19\linewidth-2\tabcolsep\relax}>{\RaggedLeft\arraybackslash}p{\dimexpr0.19\linewidth-2\tabcolsep\relax}>{\RaggedLeft\arraybackslash}p{\dimexpr0.19\linewidth-2\tabcolsep\relax}@{}}
\toprule
Model used for calibration & Carryover penalty $\gamma$ & Load penalty $\lambda_v$ & Validation RMSE \\
\midrule
Severe error carryover & 0.1610 & - & 1.0683 \\
Accumulated load & - & 0 & 1.0732 \\
Severe error carryover and accumulated load & 0.1610 & 0 & 1.0683 \\
\bottomrule
\end{tabular}
\par\smallskip\begin{minipage}{\linewidth}\footnotesize \emph{Notes:} Loads are relative to a non-Axel triple jump (one unit). For Axel jumps, the additional Axel load is added to the load for the corresponding rotation category; combinations and sequences sum the loads of their jumps. Panel B reports the association between accumulated load and score prediction errors, accounting for carryover from earlier severe errors. Coefficients may be positive or negative. Panel C uses coefficients fitted on earlier calibration data; Table~\ref{tab:a2} reports the final coefficient using all training residuals.\end{minipage}
\endgroup
\end{table}

\begin{table}[!htbp]
\centering
\caption{Predictor importance in the technical adjustment model}
\label{tab:a4}
\begingroup
\fontsize{10}{12}\selectfont
\begin{tabular}{@{}>{\RaggedRight\arraybackslash}p{\dimexpr0.75\linewidth-2\tabcolsep\relax}>{\RaggedLeft\arraybackslash}p{\dimexpr0.25\linewidth-2\tabcolsep\relax}@{}}
\toprule
Predictor & XGBoost gain importance (\%) \\
\midrule
Prior technical adjustment for the same element & 34.02 \\
Total jump rotation & 12.53 \\
Maximum jump rotation & 11.33 \\
Prior best segment score & 9.37 \\
Number of jumps in the element & 7.68 \\
Double or easier jump indicator & 4.74 \\
Prior mean rank & 3.72 \\
Jump indicator & 3.25 \\
Start order & 2.46 \\
Jump combination indicator & 2.28 \\
Quadruple jump indicator & 2.13 \\
Program position & 1.99 \\
Triple jump indicator & 1.72 \\
Axel jump indicator & 1.10 \\
Gender indicator & 0.73 \\
Jump sequence indicator & 0.54 \\
Choreographic sequence indicator & 0.29 \\
Spin indicator & 0.12 \\
Step sequence indicator & 0.01 \\
\bottomrule
\end{tabular}
\endgroup
\end{table}

\begin{table}[!htbp]
\centering
\caption{Stability of program recommendations}
\label{tab:a5}
\begingroup
\fontsize{10}{12}\selectfont
\begin{tabular}{@{}>{\RaggedRight\arraybackslash}p{\dimexpr0.8\linewidth-2\tabcolsep\relax}>{\RaggedLeft\arraybackslash}p{\dimexpr0.2\linewidth-2\tabcolsep\relax}@{}}
\toprule
Quantity & Result \\
\midrule
Unchanged element selection (\%) & 95.7 \\
Unchanged exact order (\%) & 0.04 \\
Mean score loss (points) & 0.147 \\
Median score loss (points) & 0.072 \\
90th percentile of score loss (points) & 0.355 \\
\bottomrule
\end{tabular}
\par\smallskip\begin{minipage}{\linewidth}\footnotesize \emph{Notes:} Percentages show how often the original element selection or exact order is preserved across the 2,700 recommendations obtained after varying the predicted adjustments. Score loss is the original recommendation's score minus the alternative recommendation's score, both evaluated with the original main model predictions.\end{minipage}
\endgroup
\end{table}

\begin{table}[!htbp]
\centering
\caption{Differences in expected technical score by sample and skater group}
\label{tab:a6}
\begingroup
\fontsize{10}{12}\selectfont
\par\vspace{0.6em}\noindent \textbf{Panel A. Full sample}\par\smallskip
\begin{tabular}{@{}>{\RaggedRight\arraybackslash}p{\dimexpr0.37\linewidth-2\tabcolsep\relax}>{\RaggedLeft\arraybackslash}p{\dimexpr0.105\linewidth-2\tabcolsep\relax}>{\RaggedLeft\arraybackslash}p{\dimexpr0.105\linewidth-2\tabcolsep\relax}>{\RaggedLeft\arraybackslash}p{\dimexpr0.105\linewidth-2\tabcolsep\relax}>{\RaggedLeft\arraybackslash}p{\dimexpr0.1\linewidth-2\tabcolsep\relax}>{\RaggedLeft\arraybackslash}p{\dimexpr0.105\linewidth-2\tabcolsep\relax}>{\RaggedLeft\arraybackslash}p{\dimexpr0.11\linewidth-2\tabcolsep\relax}@{}}
\toprule
Sample or group & Programs & Feasible & Mean & SD & Median & Positive difference (\%) \\
\midrule
All programs & 13,876 & 13,674 & 6.66 & 6.25 & 5.22 & 94.1 \\
Recent top six at major-event free skates & 1,072 & 1,072 & 10.10 & 7.33 & 8.51 & 99.4 \\
Other skaters & 12,804 & 12,602 & 6.37 & 6.06 & 4.97 & 93.6 \\
\bottomrule
\end{tabular}
\par\vspace{0.6em}\noindent \textbf{Panel B. Holdout programs allowing changes in content and order}\par\smallskip
\begin{tabular}{@{}>{\RaggedRight\arraybackslash}p{\dimexpr0.41\linewidth-2\tabcolsep\relax}>{\RaggedLeft\arraybackslash}p{\dimexpr0.12\linewidth-2\tabcolsep\relax}>{\RaggedLeft\arraybackslash}p{\dimexpr0.12\linewidth-2\tabcolsep\relax}>{\RaggedLeft\arraybackslash}p{\dimexpr0.11\linewidth-2\tabcolsep\relax}>{\RaggedLeft\arraybackslash}p{\dimexpr0.12\linewidth-2\tabcolsep\relax}>{\RaggedLeft\arraybackslash}p{\dimexpr0.12\linewidth-2\tabcolsep\relax}@{}}
\toprule
Sample or group & Programs & Mean & SD & Median & Positive difference (\%) \\
\midrule
All programs & 2,500 & 8.25 & 6.48 & 7.31 & 94.6 \\
Recent top six at major-event free skates & 279 & 10.36 & 7.21 & 9.29 & 99.6 \\
Other skaters & 2,221 & 7.99 & 6.33 & 7.10 & 93.9 \\
Major international events & 156 & 9.07 & 5.83 & 7.83 & 99.4 \\
Highest third of recorded TES & 833 & 7.73 & 6.58 & 6.46 & 94.5 \\
Lowest third of recorded TES & 833 & 8.81 & 6.86 & 8.13 & 93.0 \\
\bottomrule
\end{tabular}
\par\vspace{0.6em}\noindent \textbf{Panel C. Selected skaters, full sample}\par\smallskip
\begin{tabular}{@{}>{\RaggedRight\arraybackslash}p{\dimexpr0.41\linewidth-2\tabcolsep\relax}>{\RaggedLeft\arraybackslash}p{\dimexpr0.12\linewidth-2\tabcolsep\relax}>{\RaggedLeft\arraybackslash}p{\dimexpr0.12\linewidth-2\tabcolsep\relax}>{\RaggedLeft\arraybackslash}p{\dimexpr0.11\linewidth-2\tabcolsep\relax}>{\RaggedLeft\arraybackslash}p{\dimexpr0.12\linewidth-2\tabcolsep\relax}>{\RaggedLeft\arraybackslash}p{\dimexpr0.12\linewidth-2\tabcolsep\relax}@{}}
\toprule
Skater & Programs & Mean & SD & Median & Positive difference (\%) \\
\midrule
Ilia Malinin & 21 & 7.91 & 10.52 & 4.90 & 85.7 \\
Anna Shcherbakova & 19 & 9.74 & 7.43 & 9.91 & 94.7 \\
Alexandra Trusova & 21 & 13.13 & 8.38 & 12.49 & 100.0 \\
Adam Siao Him Fa & 38 & 11.82 & 7.20 & 11.92 & 100.0 \\
Yuzuru Hanyu & 13 & 9.19 & 8.58 & 11.75 & 92.3 \\
Nathan Chen & 20 & 11.09 & 9.58 & 9.63 & 95.0 \\
\bottomrule
\end{tabular}
\par\smallskip\begin{minipage}{\linewidth}\footnotesize \emph{Notes:} Differences are optimized minus observed scores under the main model, in points. Recent top six status requires an earlier senior individual top six finish in the free skate at the Olympics, World Championships, European Championships, Four Continents, or Grand Prix Final within 730 days. These events, along with the World Team Trophy, form the major international events group.\end{minipage}
\endgroup
\end{table}

\end{document}